\documentclass[a4paper,12pt]{amsart}
\usepackage[english]{babel}

\usepackage{amsmath,amsthm}
\newtheorem{theorem}{Theorem}[section]
\newtheorem{lemma}[theorem]{Lemma}
\newtheorem{corollary}[theorem]{Corollary}
\newtheorem{remark}[theorem]{Remark}
\newtheorem{example}[theorem]{Example}

\usepackage[
left=2.25cm,
right=2.25cm,
top=2.3cm,
bottom=2.3cm
]{geometry}

\title[Sharp estimates for Fej\'er kernels at Vilenkin block indices]
{Sharp estimates for Fej\'er kernels at Vilenkin block indices}

\author[I. Blahota]{Istv\'an Blahota}

\address{Institute of Mathematics and Computer Sciences\\
	University of Ny\'iregyh\'aza\\
	H-4400 Ny\'iregyh\'aza, S\'ost\'oi Street 31/b, Hungary}

\email{blahota.istvan@nye.hu}


\begin{document}
	
	\begin{abstract}

We study the $L^1$-norms of Fej\'er kernels at the block indices $M_n$ for Vilenkin systems with $m_k\geq 2$. We start with a known exact formula for these norms. We then give a one-step recurrence, two-sided bounds, and a precise asymptotic formula for their finite-level maximum.
For each integer $R\geq2$, consider the bounded Vilenkin systems with $\sup_k m_k=R$. Uniformly over all such systems, we prove
		\[
		\sup_{n\in\mathbb N}\|K_{M_n}\|_1
		=\frac1\pi\log R
		+\frac12+\frac{\gamma+\log(2/\pi)}{\pi}
		+O\left(\frac{\log R}{R}\right)
		\qquad(R\to\infty),
		\]
where $\gamma$ is the Euler--Mascheroni constant. The error term has the best possible order. Our lower bound improves an earlier estimate of Simon. The finite-level lower bound can be attained, and the upper bound is best
possible when it must hold for all levels. 

We also study the Fej\'er means $\sigma_{M_n}$. We give an approximation bound for all Vilenkin systems, including unbounded ones. For $1<p<\infty$, norm convergence of the full sequence is already known. For $p=1$, we obtain the sufficient condition
		\[
		(\log m_n)\,\omega_1(1/M_n,f)\to0
		\quad\Longrightarrow\quad
		\sigma_{M_n}f\to f\quad\text{in }L^1(G_m).
		\]
	\end{abstract}
	
	\maketitle
	
	\section{Preliminaries: Vilenkin groups and kernels}
	
	Let $\mathbb P$ be the set of positive integers and
	$\mathbb N:=\mathbb P\cup\{0\}$. Fix a sequence
	$m=(m_0,m_1,\ldots)$ of integers with $m_k\geq2$. For each
	$k\in\mathbb N$, let
	\[
	\mathbb Z_{m_k}:=\{0,1,\ldots,m_k-1\}
	\]
	be the cyclic group of order $m_k$ with addition modulo $m_k$, endowed with
	the discrete topology and normalized counting measure $\mu_k$. The compact,
	zero-dimensional Vilenkin group is
	\[
	G_m:=\prod_{k=0}^{\infty}\mathbb Z_{m_k}.
	\]
	Its elements are sequences $x=(x_0,x_1,\ldots)$ with
	$x_k\in\mathbb Z_{m_k}$. The group operation is coordinatewise addition,
	and the normalized Haar measure $\mu$ is the product measure. We write
	$L^1(G_m)$ for the usual Lebesgue space on $G_m$.
	
	We use the generalized number system associated with $m$:
	\[
	M_0:=1,
	\qquad
	M_{n+1}:=m_nM_n
	\quad(n\in\mathbb N).
	\]
	Every $n\in\mathbb N$ has a unique expansion
	\[
	n=\sum_{k=0}^{\infty}n_kM_k,
	\qquad
	n_k\in\{0,1,\ldots,m_k-1\},
	\]
	with only finitely many nonzero digits. For $n\in\mathbb P$, write
	\[
	|n|:=\max\{k\in\mathbb N:n_k\neq0\}.
	\]
	
	For $x\in G_m$ and $n\in\mathbb P$, the basic $m$-adic intervals are
	\[
	I_0(x):=G_m,
	\qquad
	I_n(x):=\{y\in G_m:y_0=x_0,\ldots,y_{n-1}=x_{n-1}\}.
	\]
	We use the notation $I_n:=I_n(0)$ and
	$J_n:=I_n\setminus I_{n+1}$. We also denote by
	\[
	e_t:=(0,\ldots,0,1,0,\ldots)
	\]
	the element whose $t$th coordinate is $1$ and whose other coordinates are
	zero.
	
	The generalized Rademacher functions are
	\[
	r_k(x):=\exp\left(\frac{2\pi\imath x_k}{m_k}\right),
	\qquad \imath^2=-1,
	\]
	and the corresponding Vilenkin system $(\varphi_n)_{n\in\mathbb N}$ is
	given by $\varphi_0\equiv1$ and
	\[
	\varphi_n(x)
	:=\prod_{k=0}^{\infty}r_k(x)^{n_k}
	=\exp\left(2\pi\imath\sum_{k=0}^{|n|}\frac{x_kn_k}{m_k}\right).
	\]
	It is called a bounded Vilenkin system if
	$\sup_{k\in\mathbb N}m_k<\infty$.
	
	For $f\in L^1(G_m)$, the Vilenkin--Fourier coefficients and partial sums are
	defined by
	\[
	\widehat f(j):=\int_{G_m}f(x)\overline{\varphi_j(x)}\,d\mu(x),
	\qquad
	S_n(f):=\sum_{j=0}^{n-1}\widehat f(j)\varphi_j.
	\]
	The Dirichlet kernels and Fej\'er means are
	\[
	D_n:=\sum_{j=0}^{n-1}\varphi_j,
	\qquad
	\sigma_n(f):=\frac1n\sum_{k=1}^nS_k(f),
	\]
	and the Fej\'er kernels are
	\[
	K_n:=\frac1n\sum_{k=1}^nD_k
	\qquad(n\in\mathbb P).
	\]
	
	For $n\in\mathbb P$, set
	\[
	R_n:=\max_{0\leq t<n}m_t.
	\]
	In the bounded case, denote
	\[
	R:=\sup_{n\in\mathbb P}R_n=\sup_{k\in\mathbb N}m_k.
	\]
	In the Walsh case, $m_t\equiv2$ and $R=2$, while every non-Walsh bounded
	Vilenkin system satisfies $R\geq3$. Throughout the paper, $\log$ denotes
	the natural logarithm.
	
	\section{Historical background and the aim of the paper}
	
	For the Walsh system, a classical result of Yano~\cite{Y} states that
	\[
	\|K_n\|_1\leq2
	\qquad(n\in\mathbb P);
	\]
	see also~\cite[p.~99]{GES} and~\cite[p.~46]{SWSP}. Toledo~\cite{T} later
	determined the exact value
	\[
	\sup_{n\in\mathbb P}\|K_n\|_1=\frac{17}{15}.
	\]
	
	For general Vilenkin systems, the behavior of the Fej\'er kernels depends
	essentially on the generating sequence. For every unbounded Vilenkin system,
	\[
	\sup_{n\in\mathbb P}\|K_n\|_1=\infty;
	\]
	see Simon~\cite[p.~94]{S}. For bounded Vilenkin systems one has uniform
	boundedness of the Fej\'er kernels; see~\cite{AVDR,PS}. G\'at and
	Goginava~\cite{GG} obtained a logarithmic-order estimate in terms of the
	generating digits. More recently, Areshidze and Tephnadze~\cite{AT} proved the
	sharp universal estimate
	\[
	\|K_n\|_1\leq\frac{17}{15\log2}\log R,
	\qquad n\geq1,
	\]
	for bounded Vilenkin systems, where $R=\sup_km_k$. The coefficient
	$17/(15\log2)$ is best possible among universal constants. Thus the general
	uniform $K_n$ problem is not pursued further here.
	
	Simon also obtained estimates along the distinguished subsequence $M_k$. In
	particular, Simon~\cite[p.~94]{S} obtained
	\begin{equation}\label{sim}
		\|K_{M_k}\|_1>\frac{1}{2\pi}\log(m_{k-1})-1.
	\end{equation}
	
For bounded generating sequences, Simon's result~\cite[p.~210]{S2}
also gives

	\[
	\|K_{M_k}\|_1\leq C\log(m_{k-1}),
	\]
where $C$ does not depend on $k$.

Areshidze and Tephnadze~\cite{AT} already gave the exact finite-sum
formula for $\|K_{M_n}\|_1$ used below. We do not claim this formula as new.
Here we use it to derive a one-step recurrence and explicit bounds for the
block norms. We show when the lower bound is attained and why the upper
bound cannot be reduced if it must hold at every level. We also find the
leading term and the constant term of the maximum in terms of $R_N$.
Our pointwise lower bound improves Simon's estimate~\eqref{sim}; the
coefficient of $\log m_{n-1}$ is $1/\pi$, instead of $1/(2\pi)$.
We also obtain a direct test for uniform boundedness of the block norms.

	Approximation by Fej\'er means has a separate classical history. For bounded
	Vilenkin systems, Skvortsov~\cite{Skvortsov} proved a modulus-of-continuity
	estimate for $\sigma_n f-f$, valid throughout each block
	$M_N\leq n<M_{N+1}$; in particular, it yields the classical approximation
	rates on Lipschitz classes. More recent results on $T$ means are given
in~\cite{AAPT}, and Anakidze and Areshidze~\cite{AA} study approximation by
Fej\'er means for bounded Vilenkin systems.
For unbounded systems the situation is markedly
	different. Price~\cite{Price} showed that, for every unbounded generating
	sequence and every $a\in G_m$, there exists $f\in C(G_m)$ for which the full
	sequence $\sigma_n f(a)$ fails to converge to $f(a)$; see also
	G\'at~\cite{Gsurvey}. On the other hand, Nurpeisov~\cite{Nurpeisov}
	characterized uniform convergence of the distinguished subsequence on
	H\"older classes: if $H_\omega(G_m)$ denotes the class determined by a
	nonincreasing null sequence $\omega=(\omega_n)$, then uniform convergence of
	$\sigma_{M_n}f$ to $f$ for every $f\in H_\omega(G_m)$ is characterized by
	\[
		\omega_{n-1}\log m_n=o(1).
	\]
	G\'at~\cite{G} subsequently proved that, for every generating sequence and
	every $f\in L^1(G_m)$,
	\[
		\sigma_{M_n}f\to f\qquad\text{almost everywhere}.
	\]
	For $1<p<\infty$, Schipp's $L^p$-norm convergence theorem for the partial
	sums~\cite{SchippLp} implies, by Ces\`aro averaging, norm convergence of the
	full sequence $\sigma_n f$.

We now apply the block-kernel formula to approximation by $\sigma_{M_n}$.
Unlike the bounds for bounded systems in~\cite{AA}, our estimate works for
any generating sequence, even an unbounded one. It concerns the block
subsequence, not all Fej\'er means, and it keeps the individual digits $m_s$
in the bound. For $p=1$, it gives the sufficient condition

	\[
		(\log m_n)\,\omega_1(1/M_n,f)\to0
		\quad\Longrightarrow\quad
		\sigma_{M_n}f\to f\quad\text{in }L^1(G_m),
	\]
	This is an $L^1$-norm result, while Nurpeisov's result above is about uniform convergence.
	
\section{Auxiliary identities}
	
	\begin{lemma}[Vilenkin~\cite{V}]
		For every $n\in\mathbb N$,
		\[
		D_{M_n}(x)=
		\begin{cases}
			M_n,&x\in I_n,\\
			0,&x\notin I_n.
		\end{cases}
		\]
	\end{lemma}

	\begin{theorem}[G\'at~\cite{G}]\label{the1}
		Let $n\in\mathbb N$. Then
		\[
		K_{M_n}(x)=
		\begin{cases}
			\displaystyle\frac{M_t}{1-r_t(x)},
			&\text{if, for some }0\leq t<n,\ 
			x\in I_t\setminus I_{t+1}
			\text{ and }x-x_te_t\in I_n,
			\\[7pt]
			\displaystyle\frac{M_n+1}{2},&x\in I_n,\\[7pt]
			0,&\text{otherwise}.
		\end{cases}
		\]
	\end{theorem}
	
	For every integer $q\geq2$, set
	\[
		b_q:=\sum_{a=1}^{q-1}\frac{1}{2\sin(\pi a/q)}.
	\]
	
	\begin{corollary}
		For every $n\in\mathbb N$,
		\begin{equation}\label{eq:block-exact}
			\|K_{M_n}\|_1
			=\frac{M_n+1}{2M_n}
			+\frac{1}{M_n}\sum_{t=0}^{n-1}M_tb_{m_t}.
		\end{equation}
	\end{corollary}
	
	\begin{proof}
		For $0\leq t<n$ and $1\leq a<m_t$, the set $I_n(ae_t)$ has measure
		$1/M_n$. Hence Theorem~\ref{the1} gives
		\begin{align*}
			\|K_{M_n}\|_1
			&=\int_{I_n}\frac{M_n+1}{2}\,d\mu
			+\sum_{t=0}^{n-1}\sum_{a=1}^{m_t-1}
			\int_{I_n(ae_t)}\frac{M_t}{|1-r_t(x)|}\,d\mu(x)\\
			&=\frac{M_n+1}{2M_n}
			+\frac{1}{M_n}\sum_{t=0}^{n-1}M_t
			\sum_{a=1}^{m_t-1}\frac{1}{|1-\exp(2\pi\imath a/m_t)|}.
		\end{align*}
		Since
		\[
		|1-\exp(2\pi\imath y)|=2|\sin(\pi y)|,
		\]
		the identity follows.
	\end{proof}

	\section{Sharp estimates for the block kernels}
	
	We write
	\[
	H_0:=0,
	\qquad
	H_j:=\sum_{a=1}^{j}\frac1a\quad(j\geq1),
	\]
	and let $\gamma$ denote Euler's constant.

	\begin{lemma}
		For every integer $q\geq2$,
		\begin{equation}\label{eq:bq-lower}
			b_q\geq
			\frac q\pi H_{\lfloor(q-1)/2\rfloor}
			+
			\begin{cases}
				\frac12,&q\text{ is even},\\
				0,&q\text{ is odd},
			\end{cases}
		\end{equation}
		and
		\begin{equation}\label{eq:bq-upper}
			b_q<\frac q2\log q<\frac{q^2}{4}.
		\end{equation}
	\end{lemma}
	
	\begin{proof}
		By symmetry, if $q=2r+1$, then
		\[
		b_q=\sum_{a=1}^{r}\frac{1}{\sin(\pi a/q)},
		\]
		while for $q=2r$,
		\[
		b_q=\sum_{a=1}^{r-1}\frac{1}{\sin(\pi a/q)}+\frac12.
		\]
		Since $\sin x\leq x$ for $x\geq0$, these identities imply
		\eqref{eq:bq-lower}.
		
		For the upper bound, use
		\begin{equation}\label{eq:harmonic-log}
			\frac1a<\log\left(\frac{2a+1}{2a-1}\right)
			\qquad(a\in\mathbb P)
		\end{equation}
		and
		\begin{equation}\label{eq:log-increment}
			\log(1+x)>\frac{x}{1+x}
			\qquad(x>0).
		\end{equation}
		If $q=2r+1$, then $\sin(\pi a/q)\geq2a/q$ for $1\leq a\leq r$, and
		therefore
		\[
		b_q\leq\frac q2\sum_{a=1}^r\frac1a
		<\frac q2\log(2r+1)=\frac q2\log q,
		\]
		where the logarithms in \eqref{eq:harmonic-log} telescope. If $q=2r$,
		then
		\[
		b_q\leq\frac q2\left(\sum_{a=1}^{r-1}\frac1a+\frac{1}{2r}\right)
		<\frac q2\log(2r)=\frac q2\log q;
		\]
		the last inequality follows from \eqref{eq:harmonic-log} and
		\eqref{eq:log-increment}. Finally, $\log q<q/2$ for $q\geq2$.
		
	\end{proof}

We also use a result of Kouba~\cite[Theorem~3.4]{Kouba}.
In our notation, set $\kappa:=\gamma+\log(2/\pi)$. Then for every
integer $q\geq2$,
\begin{equation}\label{eq:kouba-bound}
\frac q\pi(\log q+\kappa)-\frac{\pi}{72q}
<b_q<\frac q\pi(\log q+\kappa).
\end{equation}
In particular, this gives
$b_q=\frac q\pi(\log q+\kappa)+O(1/q)$ as $q\to\infty$.
The bounds \eqref{eq:bq-lower} and \eqref{eq:bq-upper}
above are independent of this result.
	
	\begin{lemma}\label{lem:bq-monotone}
		The sequence
		\[
		\left(\frac{b_q}{q-1}\right)_{q\geq2}
		\]
		is strictly increasing.
	\end{lemma}
	
	\begin{proof}
		The function
		\[
		f(x):=\frac{1}{2\sin(\pi x)}
		\]
		is strictly convex on $(0,1)$. For $1\leq a\leq q-1$,
		\[
		\frac aq
		=\frac{q-a}{q}\frac{a}{q+1}
		+\frac aq\frac{a+1}{q+1}.
		\]
		Strict convexity therefore gives
		\[
		f(a/q)
		<\frac{q-a}{q}f(a/(q+1))
		+\frac aq f((a+1)/(q+1)).
		\]
		Summing over $a=1,\ldots,q-1$, we obtain
		\[
		b_q<\frac{q-1}{q}b_{q+1},
		\]
		or equivalently
		\[
		\frac{b_q}{q-1}<\frac{b_{q+1}}q.
		\]
		This proves the assertion.
	\end{proof}
	
	\begin{theorem}\label{thm:block-recurrence}
		For every $n\in\mathbb N$,
		\begin{equation}\label{eq:block-recurrence}
			\|K_{M_{n+1}}\|_1
			=\frac{1}{m_n}\|K_{M_n}\|_1
			+\frac{m_n-1}{2m_n}+\frac{b_{m_n}}{m_n}.
		\end{equation}
		Consequently, for every $n\in\mathbb P$,
		\begin{equation}\label{eq:block-pointwise}
			\frac12+\frac{1}{2m_{n-1}}+\frac{b_{m_{n-1}}}{m_{n-1}}
			\leq\|K_{M_n}\|_1
			\leq\frac12+\frac{b_{R_n}}{R_n-1}.
		\end{equation}
	\end{theorem}
	
	\begin{proof}
		Subtracting $1/2$ from \eqref{eq:block-exact} and using
		$M_{n+1}=m_nM_n$, we get
		\[
		\|K_{M_{n+1}}\|_1-\frac12
		=\frac{\|K_{M_n}\|_1-\frac12+b_{m_n}}{m_n},
		\]
		which is equivalent to \eqref{eq:block-recurrence}.
		
		Since $\int_{G_m}K_{M_n}\,d\mu=1$, we have
		$\|K_{M_n}\|_1\geq1$. Hence \eqref{eq:block-recurrence} gives
		\[
		\|K_{M_n}\|_1\geq
		\frac{1}{m_{n-1}}
		+\frac{m_{n-1}-1}{2m_{n-1}}
		+\frac{b_{m_{n-1}}}{m_{n-1}},
		\]
		which is the lower estimate in \eqref{eq:block-pointwise}.
		
		For the upper estimate, put
		\[
		U(q):=\frac12+\frac{b_q}{q-1}\qquad(q\geq2).
		\]
		Then \eqref{eq:block-recurrence} can be written as
		\[
		\|K_{M_{n+1}}\|_1
		=\frac{1}{m_n}\|K_{M_n}\|_1
		+\left(1-\frac{1}{m_n}\right)U(m_n).
		\]
		By Lemma~\ref{lem:bq-monotone}, $U$ is strictly increasing, and
		$U(q)\geq U(2)=1$. Hence
		\[
		\|K_{M_1}\|_1
		=\frac1{m_0}+\left(1-\frac1{m_0}\right)U(m_0)
		\leq U(m_0)=U(R_1).
		\]
		If $\|K_{M_n}\|_1\leq U(R_n)$, then the preceding convex-combination
		formula gives
		\[
		\|K_{M_{n+1}}\|_1
		\leq \max\{U(R_n),U(m_n)\}=U(R_{n+1}),
		\]
		which proves the upper estimate by induction.
	\end{proof}
	
	\begin{corollary}\label{cor:simon-improvement}
		For every $n\in\mathbb P$,
		\[
		\|K_{M_n}\|_1
		>
		\frac12+\frac{1}{2m_{n-1}}
		+\frac1\pi\log\left(\frac{m_{n-1}}2\right).
		\]
		In particular, this estimate is strictly stronger than Simon's lower
		bound~\eqref{sim}.
	\end{corollary}
	
	\begin{proof}
		Let $q\geq2$. If $q=2r$, then \eqref{eq:bq-lower} and
		$H_{r-1}>\log r$ for $r\geq2$ give
		\[
		\frac{b_q}{q}>\frac1\pi\log\left(\frac q2\right),
		\]
		and the same inequality is immediate for $q=2$. If $q=2r+1$, then
		\eqref{eq:bq-lower} and $H_r>\log(r+1)>\log(q/2)$ give the same conclusion.
		Combining it with the lower estimate in \eqref{eq:block-pointwise} proves the
		first assertion.
		
		Moreover, for every $q\geq2$,
		\begin{align*}
			&\frac12+\frac{1}{2q}
			+\frac1\pi\log\left(\frac q2\right)
			-\left(\frac{1}{2\pi}\log q-1\right)
			=\frac32+\frac{1}{2q}
			+\frac{1}{2\pi}\log q-\frac1\pi\log2
			>0.
		\end{align*}
		Thus the new lower bound is strictly stronger than~\eqref{sim}.
	\end{proof}
	
	\begin{theorem}\label{thm:block-envelope}
		For every $N\in\mathbb P$,
		\begin{equation}\label{eq:block-envelope}
			\frac12+\frac{1}{2R_N}+\frac{b_{R_N}}{R_N}
			\leq\max_{0\leq n\leq N}\|K_{M_n}\|_1
			\leq\frac12+\frac{b_{R_N}}{R_N-1}.
		\end{equation}
		For every fixed $N\in\mathbb{P}$ and every prescribed integer $R\geq2$,
		the lower bound is attained by a generating sequence satisfying $R_N=R$.
		The upper bound is optimal among $N$-independent upper bounds depending only
		on $R_N$.
The first statement concerns a fixed level $N$; the second
concerns a bound that must hold for every $N$.
	\end{theorem}
	
	\begin{proof}
		The upper estimate follows immediately from
		Theorem~\ref{thm:block-recurrence}. Choose $t<N$ such that $m_t=R_N$.
		Then the lower estimate in \eqref{eq:block-pointwise} gives
		\[
		\max_{0\leq n\leq N}\|K_{M_n}\|_1
		\geq\|K_{M_{t+1}}\|_1
		\geq\frac12+\frac{1}{2R_N}+\frac{b_{R_N}}{R_N}.
		\]
		
		For the sharpness of the lower bound, take
		$m_0=\cdots=m_{N-2}=2$ and $m_{N-1}=R_N$. Then
		$\|K_{M_0}\|_1=\cdots=\|K_{M_{N-1}}\|_1=1$ and
		\[
		\|K_{M_N}\|_1
		=\frac12+\frac{1}{2R_N}+\frac{b_{R_N}}{R_N}.
		\]
		
		To see the optimality of the upper bound as an $N$-independent estimate, fix
		an integer $R\geq2$ and consider the constant-base system $m_k\equiv R$.
		Since $U(R)=\frac12+\frac{b_R}{R-1}$,
		the recurrence \eqref{eq:block-recurrence} becomes
		\[
		\|K_{M_{n+1}}\|_1-U(R)
		=\frac1R\bigl(\|K_{M_n}\|_1-U(R)\bigr).
		\]
		Therefore $\|K_{M_n}\|_1\to U(R)$, and no smaller upper bound depending
		only on $R$ can hold uniformly in $N$.
	\end{proof}
	
	\begin{corollary}\label{cor:block-bounded}
		For every bounded Vilenkin system,
		\begin{equation}\label{eq:block-bounded}
			\frac12+\frac{1}{2R}+\frac{b_R}{R}
			\leq\sup_{n\in\mathbb N}\|K_{M_n}\|_1
			\leq\frac12+\frac{b_R}{R-1}.
		\end{equation}
		In particular,
		\begin{equation}\label{eq:block-elementary}
			\frac12+\frac{1}{2R}+\frac1\pi\log\left(\frac R2\right)
			<\sup_{n\in\mathbb N}\|K_{M_n}\|_1
			<\frac12+\frac{R}{2(R-1)}\log R.
		\end{equation}
		Moreover,
		\[
		\sup_{n\in\mathbb N}\|K_{M_n}\|_1
		\leq\frac{1}{\log2}\log R
		<1.443\log R.
		\]
	\end{corollary}
	
	\begin{proof}
		Since a bounded integer-valued sequence attains its supremum, letting $N$
		increase in \eqref{eq:block-envelope} gives \eqref{eq:block-bounded}. Choose
		$t$ with $m_t=R$. Corollary~\ref{cor:simon-improvement}, applied to
		$K_{M_{t+1}}$, gives the lower estimate in \eqref{eq:block-elementary}; the
		upper estimate follows from \eqref{eq:bq-upper}.
		
		If $R=2$, then
		\[
		\sup_{n\in\mathbb N}\|K_{M_n}\|_1=1
		=\frac{1}{\log2}\log R.
		\]
		If $R\geq3$, then
		\[
		\frac12+\frac{b_R}{R-1}
		<\frac12+\frac34\log R
		\leq\left(\frac{1}{2\log3}+\frac34\right)\log R
		<\frac{1}{\log2}\log R.
		\]
		Finally, $1/\log2<1.443$.
	\end{proof}
	
	\begin{corollary}\label{cor:block-asymptotic}
		As $R_N\to\infty$,
		\begin{equation}\label{eq:block-max-asymptotic}
			\max_{0\leq n\leq N}\|K_{M_n}\|_1
			=\frac1\pi\log R_N
			+\frac12+\frac{\gamma+\log(2/\pi)}{\pi}
			+O\left(\frac{\log R_N}{R_N}\right).
		\end{equation}
		Consequently,
		\[
		\sup_{n\in\mathbb N}\|K_{M_n}\|_1<\infty
		\quad\Longleftrightarrow\quad
		\sup_{k\in\mathbb N}m_k<\infty.
		\]
		In particular, uniformly over bounded generating sequences with
		$R:=\sup_k m_k$,
		\[
			\sup_{n\in\mathbb N}\|K_{M_n}\|_1
			=\frac1\pi\log R
			+\frac12+\frac{\gamma+\log(2/\pi)}{\pi}
			+O\left(\frac{\log R}{R}\right)
			=\frac1\pi\log R+O(1)
			\qquad(R\to\infty).
		\]
	\end{corollary}
	
	\begin{proof}
		By \eqref{eq:kouba-bound}, both the lower and the upper bound in
		\eqref{eq:block-envelope} equal
		\[
		\frac1\pi\log R_N
		+\frac12+\frac{\gamma+\log(2/\pi)}{\pi}
		+O\left(\frac{\log R_N}{R_N}\right),
		\]
		which proves \eqref{eq:block-max-asymptotic} by squeezing. If the generating
		sequence is bounded, then the integer $R=\sup_km_k$ is attained; for all
		sufficiently large $N$ one has $R_N=R$, and the same argument gives the last
		asymptotic formula uniformly over generating sequences with maximal digit
		$R$.
		
		If $\sup_km_k<\infty$, Corollary~\ref{cor:block-bounded} gives
		$\sup_n\|K_{M_n}\|_1<\infty$. Conversely, if $\sup_km_k=\infty$, then
		$R_N\to\infty$, and \eqref{eq:block-max-asymptotic} implies
		\[
		\max_{0\leq n\leq N}\|K_{M_n}\|_1\to\infty.
		\]
		This proves the equivalence.
	\end{proof}

\begin{remark}[Sharpness of the error term]
The order of the error in Corollary~\ref{cor:block-asymptotic} cannot
be improved uniformly. As shown in the proof of
Theorem~\ref{thm:block-envelope}, for the constant-base system $m_k=R$,
we have
$\sup_n\|K_{M_n}\|_1=\frac12+\frac{b_R}{R-1}$.
Using \eqref{eq:kouba-bound}, we obtain
\[
\sup_n\|K_{M_n}\|_1
=\frac1\pi\log R+\frac12+\frac{\kappa}\pi
+\frac{\log R+\kappa}{\pi(R-1)}+O(R^{-2})
\qquad(R\to\infty).
\]
Thus the error is asymptotic to $(\log R)/(\pi R)$ in this example.
The term $O((\log R)/R)$ in Corollary~\ref{cor:block-asymptotic}
therefore has the best possible order.
\end{remark}
	
	\begin{corollary}
		Let $m=(p,p,\ldots)$. Then $M_n=p^n$ and
		\begin{equation}\label{eq:constant-base}
			\|K_{p^n}\|_1
			=\frac12+\frac{b_p}{p-1}
			+\left(\frac12-\frac{b_p}{p-1}\right)p^{-n}.
		\end{equation}
		Consequently,
		\[
		\sup_{n\in\mathbb N}\|K_{p^n}\|_1=\frac12+\frac{b_p}{p-1}.
		\]
		Moreover, this supremum is a strictly increasing function of the
		integer base $p\geq2$. If $p>2$, the sequence
		$(\|K_{p^n}\|_1)_{n\in\mathbb N}$ is strictly increasing to
		$1/2+b_p/(p-1)$; for $p=2$, it is identically equal to $1$.
	\end{corollary}
	
	\begin{proof}
		For a constant-base system, \eqref{eq:block-recurrence} gives
		\[
		\|K_{p^{n+1}}\|_1-\left(\frac12+\frac{b_p}{p-1}\right)
		=\frac1p\left(
		\|K_{p^n}\|_1-\frac12-\frac{b_p}{p-1}
		\right).
		\]
		Since $\|K_1\|_1=1$, this proves \eqref{eq:constant-base}. The strict
		monotonicity of the supremum with respect to $p$ follows directly from
		Lemma~\ref{lem:bq-monotone}. The remaining statements follow from
		\eqref{eq:constant-base} and the fact that
		\[
		\frac{b_p}{p-1}>\frac{b_2}{2-1}=\frac12
		\qquad (p>2).
		\]
	\end{proof}
	
	\begin{example}
		Let $m=(3,3,\ldots)$. Then
		\[
		\|K_{3^n}\|_1
		=\frac{3+2\sqrt3}{6}
		+\frac{3-2\sqrt3}{6\cdot3^n}
		\nearrow\frac{3+2\sqrt3}{6}
		\approx1.07735.
		\]
	\end{example}

\section{Approximation by the subsequence $\sigma_{M_n}$}

	Let $1\leq p<\infty$ and $f\in L^p(G_m)$. For $j\in\mathbb N$, write
	\[
	\omega_p(1/M_j,f)
	:=\sup_{h\in I_j}\|f(\cdot+h)-f(\cdot)\|_p.
	\]
	Approximation by Ces\`aro means with respect to periodic multiplicative
	orthonormal systems goes back to Efimov~\cite{E}; see also
	\cite[Theorem~3.3.1, pp.~137--139]{book}.

Anakidze and Areshidze~\cite{AA} gave approximation bounds for Fej\'er
means on bounded Vilenkin systems. Related work on $T$ means appears
in~\cite{AAPT}. Here we study only the block subsequence $\sigma_{M_N}$,
but we do not assume that the generating sequence is bounded.
Theorem~\ref{the1} lets us use the individual digits in the bound.

	\begin{theorem}\label{thm:application}
		Let $m=(m_0,m_1,\ldots)$ be an arbitrary generating sequence with
		$m_k\geq2$, let $1\leq p<\infty$, $f\in L^p(G_m)$, and $N\in\mathbb P$.
		Then
		\begin{align}
			\|\sigma_{M_N}f-f\|_p
			\leq{}&\frac{M_N+1}{2M_N}
			\omega_p(1/M_N,f)+\frac1{M_N}\sum_{s=0}^{N-1}
			M_sb_{m_s}\,\omega_p(1/M_s,f).
			\label{eq:application-exact}
		\end{align}
	\end{theorem}
	
	\begin{proof}
		We use the identity
		\[
		\sigma_{M_N}f(y)-f(y)
		=\int_{G_m}\bigl(f(y-x)-f(y)\bigr)K_{M_N}(x)\,d\mu(x).
		\]
		Using Theorem~\ref{the1}, split this integral over $I_N$ and the sets
		$I_N(ae_s)$, $0\leq s<N$, $1\leq a<m_s$. If $x\in I_N$, then
		$-x\in I_N$; the kernel equals $(M_N+1)/2$ there and
		$\mu(I_N)=1/M_N$. Hence this part contributes at most
		\[
		\frac{M_N+1}{2M_N}\omega_p(1/M_N,f).
		\]
		If $x\in I_N(ae_s)$, then $x\in I_s$, hence also $-x\in I_s$, and
		\[
		|K_{M_N}(x)|=\frac{M_s}{2\sin(\pi a/m_s)}.
		\]
		Generalized Minkowski's inequality therefore gives
		\begin{align*}
			\|\sigma_{M_N}f-f\|_p
			\leq{}&\frac{M_N+1}{2M_N}\omega_p(1/M_N,f)\\
			&+\frac1{M_N}\sum_{s=0}^{N-1}M_s\omega_p(1/M_s,f)
			\sum_{a=1}^{m_s-1}\frac{1}{2\sin(\pi a/m_s)},
		\end{align*}
		and \eqref{eq:application-exact} follows from the definition of $b_{m_s}$.
	\end{proof}

	\begin{remark}[Comparison with Anakidze and Areshidze]
	For bounded Vilenkin systems, let $R=\sup_k m_k$.
	Their Theorem~3.1~\cite{AA} gives a bound for all
	$M_N\leq n<M_{N+1}$, with coefficients $4R^3+2$ and $R^2/4$
	for the $N$th modulus and the terms
	$(M_s/M_N)\omega_p(1/M_s,f)$, respectively.
	At $n=M_N$, our coefficients are strictly smaller:
	\[
	\frac{M_N+1}{2M_N}\leq1<4R^3+2,
	\qquad b_{m_s}<\frac{m_s^2}{4}\leq\frac{R^2}{4}.
	\]
	Thus our bound is sharper at the block indices and also holds for
	unbounded systems. The bound in~\cite{AA} covers all indices in each block.
	At these scales, the two definitions of the modulus agree by
	continuity of translations in $L^p(G_m)$.
	\end{remark}

	\begin{corollary}
		Under the assumptions of Theorem~\ref{thm:application},
		\begin{align}
			\|\sigma_{M_N}f-f\|_p
			\leq{}&\omega_p(1/M_N,f)+\frac1{4\log2}\sum_{s=0}^{N-1}
			\frac{M_{s+1}}{M_N}\log m_s\,
			\omega_p(1/M_s,f)\notag\\
			\leq{}&\omega_p(1/M_N,f)
			+\frac1{4\log2}\sum_{s=0}^{N-1}
			2^{-(N-s-1)}\log m_s\,
			\omega_p(1/M_s,f).
			\label{eq:application-geometric}
		\end{align}
	\end{corollary}
	
	\begin{proof}

		For $q\geq3$, Kouba's upper bound \eqref{eq:kouba-bound} gives
		\[
		\frac{b_q}{q\log q}
		<\frac1\pi\left(1+\frac{\kappa}{\log q}\right)
		\leq\frac1\pi\left(1+\frac{\kappa}{\log3}\right)
		<\frac1{4\log2}.
		\]
		For $q=2$, equality holds because $b_2=1/2$. Therefore
		\[
		b_q\leq\frac{q\log q}{4\log2}
		\qquad(q\geq2).
		\]
		The constant $1/(4\log2)$ is best possible in this bound
		for $b_q$, since equality holds at $q=2$.
		Since $M_{s+1}=m_sM_s$, the first estimate follows from
		Theorem~\ref{thm:application}. The second follows from
		\[
		\frac{M_{s+1}}{M_N}
		=\frac1{m_{s+1}\cdots m_{N-1}}
		\leq2^{-(N-s-1)}.
		\]
	\end{proof}
	
	It is worth separating the endpoint case $p=1$ from the already known
	$L^p$ theory. For $1<p<\infty$, Schipp~\cite{SchippLp} proved norm convergence
	of the Vilenkin--Fourier partial sums $S_n f\to f$ also for unbounded generating
	sequences; see also G\'at~\cite{Gsurvey}. Ces\`aro averaging therefore gives
	$\sigma_n f\to f$ in $L^p$ for the full sequence, and hence in particular along
	$M_n$.
	
	\begin{corollary}
		Let $m=(m_0,m_1,\ldots)$ be an arbitrary generating sequence and
		$f\in L^1(G_m)$. If
		\[
			(\log m_n)\,\omega_1(1/M_n,f)\to0,
		\]
		then
		\[
			\|\sigma_{M_n}f-f\|_1\to0.
		\]
	\end{corollary}
	
	\begin{proof}
		Put
		\[
			a_n:=(\log m_n)\,\omega_1(1/M_n,f).
		\]
		By assumption, $a_n\to0$. Since $m_n\geq2$,
		\[
			0\leq\omega_1(1/M_n,f)\leq\frac{a_n}{\log2}\to0.
		\]
		The second term in \eqref{eq:application-geometric} is at most
		\[
			\frac12\sum_{k=0}^{N-1}2^{-k}a_{N-1-k}.
		\]
		Given $\varepsilon>0$, choose $J$ so that $|a_j|<\varepsilon$ for
		$j\geq J$. The terms with $N-1-k\geq J$ have total contribution less than
		$\varepsilon$. The remaining part can be written as
		\[
			\frac12\sum_{j=0}^{J-1}2^{-(N-1-j)}a_j,
		\]
		which tends to zero as $N\to\infty$. Hence the weighted sum tends to zero,
		and the assertion follows from \eqref{eq:application-geometric}.
	\end{proof}
	
	\begin{remark}
		The $L^1$ criterion above is analogous in form to Nurpeisov's uniform-norm
		criterion recalled in Section~2, but it does not follow from that result by a
		routine density argument. In fact, the obstruction is intrinsic. Convolution
		by $K_{M_n}$ has $L^1\!\to L^1$ operator norm exactly
		$\|K_{M_n}\|_1$: Young's inequality gives the upper bound, while
		$\|D_{M_n}\|_1=1$ and $D_{M_n}*K_{M_n}=K_{M_n}$ give the reverse inequality.
		By Corollary~\ref{cor:block-asymptotic}, these operator norms are unbounded
		whenever $\sup_n m_n=\infty$. The uniform boundedness principle therefore
		implies that, on every unbounded Vilenkin group, there exists
		$f\in L^1(G_m)$ such that
		\[
			\sup_n\|\sigma_{M_n}f\|_1=\infty.
		\]
		Consequently, no theorem can assert $L^1$-norm convergence of
		$\sigma_{M_n}f$ for every $f\in L^1(G_m)$ on an arbitrary unbounded
		Vilenkin group without an additional hypothesis. This norm-divergence
		phenomenon is compatible with G\'at's almost-everywhere convergence theorem
		recalled in Section~2: almost-everywhere convergence of $\sigma_{M_n}f$ does
		not imply convergence in $L^1$.
	\end{remark}


\begin{thebibliography}{99}
		
		\bibitem{AVDR}
		G.~N. Agaev, N.~Ya. Vilenkin, G.~M. Dzhafarli, and A.~I. Rubinstein,
		\emph{Multiplicative Systems of Functions and Harmonic Analysis on
			Zero-Dimensional Groups}, ELM, Baku, 1981 (Russian).
		
\bibitem{AA}
N. Anakidze and N. Areshidze,
\emph{On the approximation by Vilenkin--Fej\'er means in Lebesgue spaces},
Trans. A. Razmadze Math. Inst. \textbf{180} (2026), no.~2, 187--194.

\bibitem{AAPT}
N. Anakidze, N. Areshidze, L.-E. Persson, and G. Tephnadze,
\emph{Approximation by $T$ means with respect to Vilenkin system in Lebesgue spaces},
Eurasian Math. J. \textbf{16} (2025), no.~4, 8--22,
doi:10.32523/2077-9879-2025-16-4-08-22.

		\bibitem{AT}
		N. Areshidze and G. Tephnadze,
		\emph{Sharp logarithmic bounds for Vilenkin--Fej\'er kernels},
		preprint, 2026.
		
		\bibitem{E}
		A.~V. Efimov,
		\emph{On certain approximation properties of periodic multiplicative
			orthonormal systems},
		Mat. Sb. (N.S.) \textbf{69(111)} (1966), no.~3, 354--370 (Russian).
		
		\bibitem{G}
		G. G\'at,
		\emph{Ces\`aro means of integrable functions with respect to unbounded
			Vilenkin systems}, J. Approx. Theory \textbf{124} (2003), 25--43.
		
		\bibitem{Gsurvey}
		G. G\'at,
		\emph{Convergence of Ces\`aro means of functions with respect to unbounded
			Vilenkin systems},
		Acta Math. Acad. Paedagog. Ny\'iregyh\'aziensis \textbf{20} (2004), 141--152.
		
		\bibitem{GG}
		G. G\'at and U. Goginava,
		\emph{Norm convergence of double Fej\'er means on unbounded Vilenkin
			groups}, Anal. Math. \textbf{45} (2019), no.~1, 39--62.
		
		\bibitem{GES}
		B. Golubov, A. Efimov, and V. Skvortsov,
		\emph{Walsh Series and Transforms: Theory and Applications},
		Kluwer Academic Publishers, Dordrecht, 1991.
		
\bibitem{Kouba}
O. Kouba,
\emph{Inequalities for finite trigonometric sums. An interplay: with some
series related to harmonic numbers},
J. Inequal. Appl. \textbf{2016} (2016), article~173,
doi:10.1186/s13660-016-1112-2.

		\bibitem{Nurpeisov}
		R.~Zh. Nurpeisov,
		\emph{On the uniform $(C,1)$ summability of Fourier series and integrability
			of series with respect to multiplicative orthonormal systems},
		Anal. Math. \textbf{15} (1989), 127--143.
		
		\bibitem{PS}
		J. P\'al and P. Simon,
		\emph{On a generalization of the concept of derivative},
		Acta Math. Acad. Sci. Hungar. \textbf{29} (1977), no.~1--2, 155--164.
		
		\bibitem{Price}
		J.~J. Price,
		\emph{Certain groups of orthonormal step functions},
		Canadian J. Math. \textbf{9} (1957), 413--425,
		doi:10.4153/CJM-1957-049-x.
		
		\bibitem{book}
		L.-E. Persson, G. Tephnadze, and F. Weisz,
		\emph{Martingale Hardy Spaces and Summability of One-Dimensional
			Vilenkin-Fourier Series}, Springer Monographs in Mathematics,
		Birkh\"auser/Springer, Cham, 2022,
		doi:10.1007/978-3-031-14459-2.
		
		\bibitem{S}
		P. Simon,
		\emph{Investigations with respect to the Vilenkin system},
		Ann. Univ. Sci. Budapest. E\"otv\"os Sect. Math. \textbf{27} (1984),
		87--101.
		
		\bibitem{S2}
		P. Simon,
		\emph{Ces\`aro means of Vilenkin--Fourier series},
		Publ. Math. Debrecen \textbf{59} (2001), no.~1--2, 203--219.
		
		\bibitem{SchippLp}
		F. Schipp,
		\emph{On $L^p$-norm convergence of series with respect to product systems},
		Anal. Math. \textbf{2} (1976), no.~1, 49--64.
		
		\bibitem{Skvortsov}
		V.~A. Skvortsov,
		\emph{Ces\`aro means of Fourier series with respect to multiplicative systems},
		Vestnik Moskov. Univ. Ser.~I Mat. Mekh. (1982), no.~1, 7--11.
		
		\bibitem{SWSP}
		F. Schipp, W.~R. Wade, P. Simon, and J. P\'al,
		\emph{Walsh Series: An Introduction to Dyadic Harmonic Analysis},
		Adam Hilger, Bristol--New York, 1990.
		
		\bibitem{T}
		R. Toledo,
		\emph{On the boundedness of the $L^1$-norm of Walsh--Fej\'er kernels},
		J. Math. Anal. Appl. \textbf{457} (2018), no.~1, 153--178.
		
		\bibitem{V}
		N.~Ya. Vilenkin,
		\emph{On a class of complete orthonormal systems},
		Izv. Akad. Nauk SSSR Ser. Mat. \textbf{11} (1947), 363--400 (Russian).
		
		\bibitem{Y}
		Sh. Yano,
		\emph{On Walsh--Fourier series},
		Tohoku Math. J. \textbf{3} (1951), 223--242.
		
	\end{thebibliography}
\end{document}